\documentclass[14pt, reqno]{amsart}
\usepackage{amsmath,amsthm,amssymb,amsfonts,amscd}
\usepackage{mathrsfs}
\usepackage{bbm}
\usepackage{bbding}
\usepackage{graphicx,latexsym}
\usepackage[backref=page]{hyperref}
\usepackage{hyperref}
\usepackage{geometry}
\usepackage{color}
\usepackage{xcolor}

\newcommand{\rev}[1]{{\color{red}#1}}
\newcommand{\dyadic}{\mathrm{dyadic}} 

\usepackage{enumitem}

\numberwithin{equation}{section}

\theoremstyle{plain}
\newtheorem{theorem}{Theorem}[section]
\newtheorem{lemma}[theorem]{Lemma}

\newtheorem{proposition}[theorem]{Proposition}

\theoremstyle{definition}

\theoremstyle{remark}
\newtheorem{remark}[theorem]{Remark}

\renewcommand{\Re}{\operatorname{Re}}
\renewcommand{\Im}{\operatorname{Im}}

\newcommand{\supp}{\operatorname{supp}}

\newcommand{\sym}{\operatorname{sym}}

\newcommand{\GL}{\operatorname{GL}}

\newcommand{\mS}{\mathcal{S}}

\newcommand{\dd}{\mathrm{d}}

\makeatletter
\def\@tocline#1#2#3#4#5#6#7{\relax
  \ifnum #1>\c@tocdepth 
  \else
    \par \addpenalty\@secpenalty\addvspace{#2}%
    \begingroup \hyphenpenalty\@M
    \@ifempty{#4}{%
      \@tempdima\csname r@tocindent\number#1\endcsname\relax
    }{%
      \@tempdima#4\relax
    }%
    \parindent\z@ \leftskip#3\relax \advance\leftskip\@tempdima\relax
    \rightskip\@pnumwidth plus4em \parfillskip-\@pnumwidth
    #5\leavevmode\hskip-\@tempdima
      \ifcase #1
       \or\or \hskip 1em \or \hskip 2em \else \hskip 3em \fi%
      #6\nobreak\relax
    \hfill\hbox to\@pnumwidth{\@tocpagenum{#7}}\par
    \nobreak
    \endgroup
  \fi}
\makeatother

\begin{document}

\title[The critical zeros of symmetric square $L$-functions on families]
{The critical zeros of symmetric square $L$-functions on families}
\author{Bingrong Huang}
\address{Data Science Institute and School of Mathematics \\ Shandong University \\ Jinan \\ Shandong 250100 \\China}
\email{brhuang@sdu.edu.cn}
\author{Liangxun Li}
\address{Mathematical Research Center \\ Shandong University \\ Jinan \\ Shandong 250100 \\China}
\email{lilxmath@163.com}
\author{Zhao Xu}
\address{School of Mathematics \\ Shandong University \\ Jinan \\ Shandong 250100 \\China}
\email{zxu@sdu.edu.cn}

\date{\today}

\begin{abstract}
Let $\phi$ range over the Hecke--Maass cusp forms
for $\mathrm{SL}_2(\mathbb{Z})$ with spectral parameter
$K \leq t_\phi \leq 2K$.
For $K^{1+\varepsilon} \leq T \leq K^{4/3-\varepsilon}$,
we prove that for almost all such $\phi$, the symmetric square $L$-function
$L(s,\operatorname{sym}^2\phi)$ has at least one zero $\rho$ on the
critical line with $T \leq \Im\rho \leq 2T$.
The proof uses a hybrid second moment estimate for twisted sums of
symmetric square coefficients to detect sign changes of the associated
Hardy $Z$-functions.
\end{abstract}


\thanks{This work was supported by the Key R\&D Program of Shandong Province, China (Nos. 2026ZLYS01 and 2026CXPT038) and the Scientific Research Innovation Capability Support Project for Young Faculty (No. SRICSPYF-ZY2025158).}

\maketitle

\section{Introduction}\label{section:Intr}
The distribution of zeros of $L$-functions is a central topic in number theory.
Let $\Phi$ be a cuspidal automorphic representation on $\rm GL_d(\mathbb{A}_{\mathbb{Q}})$, with associated $L$-function $L(s,\Phi)$.
A basic question is how many of its zeros lie on the critical line $\Re(s)=1/2$.
Such zeros are called critical zeros, and the Generalized Riemann Hypothesis (GRH) asserts that all non-trivial zeros are critical.
Let $N(T,\Phi)$ count the zeros $\rho$ with $0\leq\Re\rho\leq1$ and $0<\Im\rho\leq T$, with multiplicity.
The standard zero-counting formula gives
\begin{equation}
N(T, \Phi)=\frac{T}{2\pi}\log\left(q_{\Phi}\left(\frac{T}{2\pi e}\right)^d\right)+O_{\Phi}(\log T),
\end{equation}
where $q_\Phi$ is the conductor of $L(s,\Phi)$; see \cite[Theorem 5.8]{IK04}.
Thus GRH predicts that the number of critical zeros up to height $T$ is of order $T\log T$.
Unconditional results of this strength are known in some low-degree cases.
For the Riemann zeta-function, Hardy \cite{Hardy14} proved the existence of infinitely many critical zeros.
Hardy and Littlewood \cite{HL21} obtained a lower bound of order $T$ for their number up to height $T$, and Selberg \cite{Sel42} later proved that a positive proportion of the non-trivial zeros are critical.
Explicit lower bounds for this proportion were subsequently obtained by Levinson \cite{Lev74} and Conrey \cite{Con89}.
For even Hecke--Maass cusp forms on $\rm SL_2(\mathbb{Z})$, Epstein, Hafner and Sarnak \cite{EHS85} proved a lower bound of order $T$ for the number of critical zeros up to height $T$. Hafner \cite{Haf87} subsequently established a positive-proportion result. 
On this topic, there are many other more recent results.

Beyond degree two, no general analogue is known for individual automorphic $L$-functions.
In particular, Hardy's theorem for an individual standard $\GL(3)$ $L$-function remains open.
One can nevertheless make progress by averaging over families.
Recently, Conrey, Kwan, Lin and Turnage-Butterbaugh \cite[Corollary 1.1]{CKLT26} proved a positive-proportion result for critical zeros averaged over primitive Dirichlet twists of a fixed self-dual cuspidal $\rm PGL(3)$ representation.

In this paper, we consider spectral families of symmetric square $L$-functions.
Let $\sym^2\phi$ be the symmetric square lift of a Hecke--Maass cusp form $\phi$ on $\rm SL_2(\mathbb{Z})$ with Laplace eigenvalue $\frac14+t_\phi^2$.
The associated $L$-function is defined by
\begin{equation}
    L(s,\sym^2\phi)=\sum_{n\geq 1}\frac{\lambda_{\sym^2\phi}(n)}{n^s}, \quad \Re(s)>1,
\end{equation}
where
\begin{equation}\label{eqn:DirichletCoefficient}
\lambda_{\sym^2\phi}(n)=\sum_{d^2m=n}\lambda_\phi(m^2)
\end{equation}
and $\lambda_\phi(n)$ denotes the $n$-th Hecke eigenvalue of $\phi$.
By the symmetric square lifting of Gelbart and Jacquet \cite{GJ78}, $L(s, \sym^2\phi)$ admits analytic continuation to the whole complex plane and satisfies the functional equation
\begin{equation}\label{eqn:FE}
    L(s, \sym^2\phi) L_{\infty}(s, \sym^2\phi)=L(1-s, \sym^2\phi) L_{\infty}(1-s, \sym^2\phi),
\end{equation}
where
\begin{equation}
    L_{\infty}(s, \sym^2\phi)=\pi^{-\frac{3}{2}s}\Gamma\left(\frac{s}{2}\right)\Gamma\left(\frac{s+2it_\phi}{2}\right)\Gamma\left(\frac{s-2it_\phi}{2}\right).
\end{equation}
Our main result shows that, in a suitable range of $T$ and $K$,
for almost all $\phi$ with $K \leq t_\phi \leq 2K$,
the $L$-function $L(s,\operatorname{sym}^2\phi)$ has at least one
critical zero at a height between $T$ and $2T$.
\begin{theorem}\label{theorem:zero}
Let $T, K\geq 2$ be large with $K^{1+\varepsilon}\leq T\leq K^{4/3-\varepsilon}$.
Then we have
\begin{align*}
\sum_{K\leq t_\phi\leq 2K\atop N_0(T, \sym^2\phi)\geq 1}1
&=\left(1+O_{\varepsilon}\left(T^{\varepsilon/10}
\left(\frac{K^2}{T^2}+\frac{T^3}{K^4}\right)\right)\right)
\sum_{K\leq t_\phi\leq 2K}1
\end{align*}
as $K\rightarrow +\infty$,
where $N_0(T, \sym^2\phi)$ denotes the number of critical zeros for $L(s, \sym^2\phi)$ in the vertical segment $[1/2+iT, 1/2+i2T].$
\end{theorem}
\begin{remark}
Theorem \ref{theorem:zero} concerns the proportion of forms with a critical zero in the stated interval.
This differs from an averaged positive-proportion estimate of the form
\begin{equation}\label{eqn:densityresult}
\sum_{\phi\in \mathcal{F}}N_0(T, \sym^2\phi)\gg |\mathcal{F}|\cdot T\log T,
\end{equation}
where $\mathcal{F}$ is a spectral family.
Such an estimate allows the critical zeros to be concentrated in a proper subfamily, whereas our theorem shows that the proportion of forms having a critical zero tends to one.
\end{remark}

We detect these zeros through sign changes of the associated Hardy $Z$-function.
Following Hardy's construction for the $\zeta$-function, we use the analogous function for $L(s,\sym^2\phi)$; see also \cite[Section 3.2]{KL23Non-linear}.
Choose a continuous real-valued function $\theta_\phi(t)$ satisfying
\begin{equation}\label{eqn:e^2theta_f}
e^{2i\theta_\phi(t)}=\frac{L_{\infty}(\frac{1}{2}+it,\sym^2\phi)}{L_{\infty}(\frac{1}{2}-it,\sym^2\phi)}.
\end{equation}
We define the $Z$-function for $\sym^2\phi$ by
\begin{equation}\label{eqn:defZ}
    Z(t,\sym^2\phi):=e^{i\theta_\phi(t)}L\Big(\frac{1}{2}+it,\sym^2\phi\Big).
\end{equation}
The functional equation \eqref{eqn:FE}, together with the reality of the Dirichlet coefficients, gives
\[
Z(t, \sym^2\phi)=\overline{Z(t,\sym^2\phi)}.
\]
Thus $Z(t,\sym^2\phi)$ is a continuous real-valued function.

A sign change in $(T,2T)$ follows from the strict inequality
\begin{equation}\label{eqn:Z-ineq}
   \Big|\int_{T}^{2T}Z(t,\sym^2\phi)\dd t\Big|<\int_{T}^{2T}|Z(t,\sym^2\phi)|\dd t.
\end{equation}
Since the zeros of $Z(t,\sym^2\phi)$ are precisely the critical zeros of $L(s,\sym^2\phi)$, this gives a zero at a height between $T$ and $2T$.
The main difficulty is to obtain a sufficiently small upper bound for the left-hand side of \eqref{eqn:Z-ineq}.
For a fixed form $\phi$, stationary phase shows that a bound of the following shape would suffice, with a fixed smooth weight on $n\asymp N$ suppressed:
\begin{equation}\label{eqn:ats_bound}
    \sum_{n\asymp N}\lambda_{\sym^2\phi}(n)e\Big(-\frac{3}{2}n^{\frac{2}{3}}\Big)\ll_{\phi} N^{\frac{5}{6}-\delta}
\end{equation}
for some $\delta>0$, where $N\asymp T^{3/2}$.
Such analytically twisted sums also arise in subconvexity and Rankin--Selberg problems \cite{Munshi15,Huang21}.
Kaneko and Leung \cite[Corollary 3.3]{KL23Non-linear} obtain
\[
\Big|\int_{T}^{2T}Z(t,\sym^2\phi)\dd t\Big|\ll_\phi T^{\frac{7}{6}+\varepsilon}.
\]
The same bound follows from Cauchy--Schwarz and the second-moment
estimate of Dasgupta, Leung and Young \cite[Theorem 1.1]{DLY24},
but it does not give the saving needed for \eqref{eqn:Z-ineq}.
The right-hand side of \eqref{eqn:Z-ineq} is the absolute first moment.
For a fixed cuspidal $L$-function, one expects
\begin{equation}
    \int_T^{2T}\left|L\Big(\frac12+it,\Phi\Big)\right|\dd t
    =T^{1+o(1)}.
\end{equation}
The lower bound is known in arbitrary degree, while the corresponding
upper bound follows from known second-moment estimates in degrees one
and two and remains open in general in higher degree.
Here we only need a lower bound uniform in the spectral parameter,
which we establish in \S\ref{sec:lowerboundforZ}.

To obtain the required cancellation in the integral of $Z$,
we prove the following bound for the spectral second moment
of a smoothed version of the signed integral in (1.9).
\begin{theorem}\label{theorem:ZmomentTlarge}
    Let $T, K\geq 2$ be large with $ K^{1+\varepsilon}\leq T\leq K^{2-\varepsilon}$.
    Let the function $V\in \mathcal{C}_c^{\infty}[1, 2]$ be nonnegative and not identically zero.
    Then  we have
    \begin{equation}\label{eqn:Spetralbound_intZ}
         \sum_{K\leq t_\phi\leq 2K}\left|\int_{\mathbb{R}}V\Big(\frac{t}{T}\Big)Z(t, \sym^2\phi)\dd t\right|^2
    \ll_{V, \varepsilon}  T^{\varepsilon/10}\Big(K^{4}+T^{3/2}K^2+{T^5}K^{-2}\Big),
    \end{equation}
for any $\varepsilon>0$.
\end{theorem}
\begin{remark}
In the range of Theorem \ref{theorem:zero}, \eqref{eqn:Spetralbound_intZ} implies
\begin{equation*}
\sum_{K\leq t_\phi\leq 2K}\left|\int_{\mathbb{R}}V\Big(\frac{t}{T}\Big)
Z(t,\sym^2\phi)\dd t\right|^2\ll_{V, \varepsilon} T^{-\varepsilon}\sum_{K\leq t_\phi\leq 2K}
\left(\int_{\mathbb{R}}V\Big(\frac{t}{T}\Big)|Z(t,\sym^2\phi)|\dd t\right)^2.
\end{equation*}
This is an averaged form of \eqref{eqn:Z-ineq} and provides a family version of Hardy's theorem
for symmetric square $L$-functions.
\end{remark}

To prove Theorem \ref{theorem:ZmomentTlarge}, we apply the approximate functional equation and stationary phase.
In the range of Theorem \ref{theorem:zero}, the required cancellation is reflected in the following model estimate, with smooth weights suppressed:
\begin{equation}\label{eqn:2m_twist}
\sum_{t_\phi\sim K}\left|\sum_{n\asymp T^{3/2}}\lambda_{\sym^2\phi}(n)e\Big(-\frac{3}{2}n^{2/3}+\frac{t_\phi^2}{2\pi^2n^{2/3}}+\cdots\Big)\right|^2
\ll T^{5/2-\varepsilon}K^2.
\end{equation}
Compared with \eqref{eqn:ats_bound}, the phase contains a secondary term depending on $t_\phi$.
We retain the exact phase from Lemma \ref{lemma:I_bound} and apply Mellin inversion to the remaining oscillatory weight.
Its Mellin transform is essentially supported on $t\asymp K^2/T$ and has a uniformly bounded squared $L^2$-norm.
This separates the dependence on $n$ and $t_\phi$.
By Lemma \ref{lemma:I_boundseparate}, it therefore suffices to prove the following hybrid second-moment estimate, again suppressing a fixed smooth weight:
\begin{equation}
\sum_{t_\phi\sim K}\int_{t\asymp K^2/T}\left|\sum_{n\asymp T^{3/2}}\lambda_{\sym^2\phi}(n)e\Big(-\frac{3}{2}n^{2/3}\Big)n^{-it}\right|^2\dd t
\ll T^{5/2-\varepsilon}K^2.
\end{equation}
We deduce (1.14) from the following proposition by taking
$\alpha=2/3$, $M=T^{3/2}$ and $Y\asymp K^2/T$.
\begin{proposition}\label{theorem:2m_GL3}
Let $T, M, K, Y\geq 1$ with $T\geq K^{1+\varepsilon}$, $T^{1+\varepsilon}\leq M\leq T^{2-\varepsilon}$, and $Y\leq T^{1-\varepsilon}$.
Let $W$ be a smooth function with compact support in $\mathbb{R}_{>0}$ and satisfying $x^{j}W^{(j)}(x)\ll_{W, j}1$ for any fixed integer $j\geq 0$.
Then for any fixed $\alpha\in(0, 1)$, we have
\begin{equation}
    \sum_{K\leq t_\phi\leq 2K}
    \int_{Y}^{2Y}\Big|\sum_{m\geq 1}W\Big(\frac{m}{M}\Big)\lambda_{\sym^2\phi}(m)
     e^{iT(\frac{m}{M})^{\alpha}}m^{iy}\Big|^2\dd y
    \ll_{W, \alpha, \varepsilon} T^{\varepsilon}\Big(Y K^2 M+YM^2+ \frac{TM^3}{K^2}\Big).
\end{equation}
\end{proposition}
Individual estimates for analytically twisted sums of Fourier coefficients have been studied extensively.
In the $\mathrm{GL}(3)$ setting, Ren and Ye \cite{RY15} investigated nonlinear twists and the associated resonance phenomena.
Huang \cite[Theorem 9]{Huang21} obtained estimates for power phases with the length of summation and the oscillation parameter varying independently.
Bounds for fractional power phases were also established by Kumar, Mallesham and Singh \cite{KMS22}, and subsequently refined by Kaneko and Leung \cite{KL23Non-linear}.

These estimates concern a fixed form.
Proposition \ref{theorem:2m_GL3} treats a spectral family, with explicit dependence on $t_\phi\sim K$.
Besides the power phase $T(m/M)^\alpha$, our sum contains the logarithmic oscillation $y\log(m/M)$.
This additional oscillation must be controlled together with the varying spectral parameter.
Our proof uses the trace formula and Poisson summation, and is related to work on second moments of symmetric square $L$-functions over long spectral intervals \cite{LS95} and on quantum variance \cite{LS03,LS04}.
The $y$-integral further restricts the difference between the dual variables and thus shortens the effective dual sums, in a way similar to Gallagher's mean-value lemma \cite{Ga70}.

\medskip
{\textbf{Organization of the paper.}
\S 2 collects the analytic tools.
In \S 3, we reduce the integral of the $Z$-function to a hybrid second moment of twisted symmetric square coefficients.
\S 4 proves Proposition \ref{theorem:2m_GL3}.
\S 5 establishes the uniform lower bound for the absolute first moment.
Finally, \S 6 combines these estimates to prove Theorems \ref{theorem:ZmomentTlarge} and \ref{theorem:zero}.

\medskip
\textbf{Notation.}
Throughout the paper, $\varepsilon$ denotes an arbitrarily small positive number, which may vary from one occurrence to another.
We write $e(x)=e^{2\pi i x}$ and $e_m(x)=e(x/m)$.
The notation $y\asymp Y$ means that $c_1Y\leq y\leq c_2Y$ for fixed positive constants $c_1,c_2$, while $y\sim Y$ means $Y<y\leq2Y$.
The symbols $\ll$ and $O(\cdot)$ have their usual meanings, with dependence on parameters indicated by subscripts.
The notation $\sum_X^{\dyadic}$, also written $\sum_{X:\mathrm{dyadic}}$, means that $X$ runs over powers of $2$ in the stated range.
We write $\int_{(\sigma)}$ for integration upwards along the line $\Re(s)=\sigma$.
Sums over $\phi$ run over an orthonormal basis of Hecke--Maass cusp forms on $\rm SL_2(\mathbb{Z})$.

\section{Analytic Preliminaries}
\subsection{Approximate functional equations}
To study the $Z$-function, we need the following uniform approximate functional equations.
\begin{lemma}\label{lemma:AFE1}
Let $T\geq 2$ and $t\asymp T$. Then, for $t_\phi\leq T^{1-\varepsilon}$,
we have
\begin{multline}\label{eqn:AFE1}
L\Big(\frac{1}{2}+it, \sym^2\phi\Big)=
\sum_{n\leq T^{3/2+\varepsilon}}\frac{\lambda_{\sym^2\phi}(n)}{n^{\frac{1}{2}+it}}V(n, t, t_\phi)
        \\+\frac{L_\infty(1/2-it, \sym^2\phi)}{L_\infty(1/2+it, \sym^2\phi)}\sum_{n\leq T^{3/2+\varepsilon}}\frac{\lambda_{\sym^2\phi}(n)}{n^{\frac{1}{2}-it}}V(n, -t, t_\phi)+O(T^{-2027}),
\end{multline}
where
\begin{equation}\label{eqn:V-def}
V(x, \pm t, t_\phi):=\frac{1}{2\pi i}\int_{(2)}\frac{L_\infty(1/2\pm it+u, \sym^2\phi)}{L_\infty(1/2\pm it, \sym^2\phi)}e^{u^2}x^{-u}\frac{\dd u}{u},
\end{equation}
for $x\geq 1$. Moreover, for integers $j_1, j_2,j_3\geq 0$ and every $A>0$, we have
\begin{equation}\label{eqn:V-derivativebounds}
x^{j_1}T^{j_2}t_\phi^{j_3}\frac{\partial^{j_1}}{\partial x^{j_1}}\frac{\partial^{j_2}}{\partial t^{j_2}}\frac{\partial^{j_3}}{\partial t_\phi^{j_3}}V(x, \pm t, t_\phi)
\ll_{j_1, j_2, j_3, A, \varepsilon} \left(1+\frac{x}{T^{3/2}}\right)^{-A}.
\end{equation}
\end{lemma}
\begin{proof}
  See \cite[\S 5.2]{IK04}.
\end{proof}
\begin{lemma}\label{lemma:AFE2}
Let $T\geq 1$ be sufficiently large and $t\asymp T$. Then, for $t_\phi\leq T^{1-\varepsilon}$ we have
\begin{equation}\label{eqn:AFEreal}
Z(t, \sym^2\phi)=\sum_{\pm}\sum_{n\leq T^{3/2+\varepsilon}}\frac{\lambda_{\sym^2\phi}(n)}{n^{\frac{1}{2}\pm it}}V(n, \pm t, t_\phi)e^{\pm i (h(t, t_\phi)-3\pi/8)}
+O(T^{-1/4+\varepsilon}),
\end{equation}
where $V$ is defined in Lemma \ref{lemma:AFE1}
and
\begin{equation}\label{eqn:h(n,k_f)=}
h(t, t_\phi)=\frac t2\log t+\frac{t+2t_\phi}{2}\log(t+2t_\phi)+\frac{t-2t_\phi}{2}\log(t-2t_\phi)-\frac{3t}{2}\log(2\pi e).
\end{equation}
\end{lemma}
\begin{proof}
Let $\log\Gamma(z)$ denote the holomorphic branch on $\Re z>0$ which is real on the positive real axis.
By \eqref{eqn:e^2theta_f}, we can take
\begin{equation}\label{eqn:theta_f=}
\theta_\phi(t)=-\frac{3t}{2}\log\pi
+\Im\log\Gamma\left(\frac14+\frac{it}{2}\right)+\Im\log\Gamma\left(\frac14+\frac{i(t+2t_\phi)}2\right)
+\Im\log\Gamma\left(\frac14+\frac{i(t-2t_\phi)}2\right).
\end{equation}
By Stirling's formula, for $t\asymp T$,
\[
\Im\log\Gamma\left(\frac14+\frac{it}{2}\right)=\frac t2\log\frac{t}{2e}-\frac{\pi}{8}+\frac1{48t}+O(T^{-3}).
\]
Since $t_\phi\leq T^{1-\varepsilon}$, inserting the above asymptotic in \eqref{eqn:theta_f=}, we get
\[
\theta_\phi(t)=h(t; t_\phi)-\frac{3\pi}{8}+\frac{3t^2-4t_\phi^2}{48t(t^2-4t_\phi^2)}+O(T^{-3}),
\]
where
\[
h(t;t_\phi)=\frac t2\log t+\frac{t+2t_\phi}{2}\log(t+2t_\phi)+\frac{t-2t_\phi}{2}\log(t-2t_\phi)-\frac{3t}{2}\log(2\pi e).
\]
By Lemma \ref{lemma:AFE1} and the approximation $e^{\pm i (\theta_\phi(t)-h(t, t_\phi)+3\pi/8)}=1+O(T^{-1})$, we have
\begin{align*}
Z(t, \sym^2\phi)&=\sum_{\pm}\sum_{n\leq T^{3/2+\varepsilon}}\frac{\lambda_{\sym^2\phi}(n)}{n^{\frac{1}{2}\pm it}}V(n, \pm t, t_\phi)e^{\pm i\theta_\phi(t)}
+O(T^{-2027})\\
&=\sum_{\pm}\sum_{n\leq T^{3/2+\varepsilon}}\frac{\lambda_{\sym^2\phi}(n)}{n^{\frac{1}{2}\pm it}}V(n, \pm t, t_\phi)e^{\pm i (h(t, t_\phi)-3\pi/8)}+O(T^{-1/4+\varepsilon}),
\end{align*}
The error term is bounded by
\begin{multline*}
T^{-1}\sum_{n\leq T^{3/2+\varepsilon}}\frac{|\lambda_{\sym^2\phi}(n)|}{\sqrt{n}}|V(n, \pm t, t_\phi)|\\
\ll
T^{-1}\left(\sum_{n\leq T^{3/2+\varepsilon}}|\lambda_{\sym^2\phi}(n)|^2\right)^{1/2}
\left(\sum_{n\leq T^{3/2+\varepsilon}}\frac{|V(n, \pm t, t_\phi)|^2}{n}\right)^{1/2}\ll
T^{-1/4+\varepsilon},
\end{multline*}
where we used \cite[Lemma 3.2]{LY12}, which gives, uniformly for $X\geq 1$,
\begin{equation}\label{eqn:RSonaverage}
\sum_{n\leq X}|\lambda_{\sym^2\phi}(n)|^2\ll X^{1+\varepsilon}t_\phi^\varepsilon.
\end{equation}
This completes the proof.
\end{proof}

\subsection{Oscillatory integrals}
Let $\mathcal{F}$ be an index set and $X=X_T: \mathcal{F} \rightarrow \mathbb{R}_{\geq 1}$ be a function of $T \in \mathcal{F}$.
 A family $\left\{w_T\right\}_{T \in \mathcal{F}}$ of smooth functions supported on a product of dyadic intervals in $\mathbb{R}_{>0}^d$ is called $X$-inert if for each $j=\left(j_1, \cdots, j_d\right) \in \mathbb{Z}_{\geq 0}^d$ we have
\begin{equation}\label{eqn:def_inert}
    C_{\mathcal{F}}\left(j_1, \cdots, j_d\right):=\sup _{T \in \mathcal{F}} \sup _{\left(x_1, \ldots, x_d\right) \in \mathbb{R}_{>0}^d} X_T^{-j_1-\cdots-j_d}\left|x_1^{j_1} \cdots x_d^{j_d} w_T^{\left(j_1, \cdots, j_d\right)}\left(x_1, \cdots, x_d\right)\right|<\infty .
\end{equation}
We will use the following lemmas several times.
\begin{lemma}\label{lemma:Int_bound}
 Let $Y\geq 1$. Let $X, V, R, Q>0$ and suppose that $w=w_T$ is a smooth function with $\supp w\subset [\alpha, \beta]$ satisfying $w^{(j)}\ll XV^{-j}$ for all $j\geq 0$. Suppose that on the support of $w$, $h=h_T$ is real-valued and smooth and satisfies $|h'(\xi)|\gg R$ and $h^{(j)}(\xi)\ll YQ^{-j}$, for all $j\geq 2$. Then for arbitrarily large $A$, we have
    \begin{equation}
    I=\int_{-\infty}^{\infty} w(t) e^{i h(t)} \dd t
    \ll (\beta-\alpha)X
    \left[\Big(\frac{QR}{\sqrt{Y}}\Big)^{-A}+
    (RV)^{-A}\right].
    \end{equation}
\end{lemma}
\begin{proof}
    See \cite[Lemma 8.1]{BKY13}.
\end{proof}
\begin{lemma}\label{lemma:spl}
  Suppose $w_T$ is $X$-inert in $t_1, \cdots, t_d$, supported on $t_1 \asymp Z$ and $t_i \asymp X_i$ for $i=2, \cdots, d$. Suppose that on the support of $w_T, \phi=\phi_T$ satisfies
\[
\frac{\partial^{a_1+a_2+\cdots+a_d}}{\partial t_1^{a_1} \cdots \partial t_d^{a_d}} \phi\left(t_1, t_2, \cdots, t_d\right) \ll_{C_{\mathcal{F}}} \frac{Y}{Z^{a_1}} \frac{1}{X_2^{a_2} \cdots X_d^{a_d}},
\]
for all $a_1, \cdots, a_d \in \mathbb{N}$ with $a_1 \geq 1$. Suppose $\phi^{\prime \prime}\left(t_1, t_2, \cdots, t_d\right) \gg \frac{Y}{Z^2}$ (here and later, $\phi^{\prime}$ and $\phi^{\prime \prime}$ denote the derivative with respect to $\left.t_1\right)$, for all $t_1, t_2, \cdots, t_d$ in the support of $w_T$, and for each $t_2, \cdots, t_d$ in the support of $\phi$ there exists $t_0 \asymp Z$ such that $\phi^{\prime}\left(t_0, t_2, \cdots, t_d\right)=0$. Suppose that $Y / X^2 \geq R$ for some $R \geq 1$. Then
\begin{equation}\label{eqn: spm}
I=\int_{\mathbb{R}} e^{i \phi\left(t_1, \cdots, t_d\right)} w_T\left(t_1, \cdots, t_d\right) d t_1=\frac{Z}{\sqrt{Y}} e^{i \phi\left(t_0, t_2, \cdots, t_d\right)} W_T\left(t_2, \cdots, t_d\right)+O_A\left(Z R^{-A}\right),
\end{equation}
for some $X$-inert family of functions $W_T$, and where $A>0$ may be taken to be arbitrarily large.
\begin{proof}
    See \cite[\S 8]{BKY13} and \cite{KPY19}.
\end{proof}
\end{lemma}

\subsection{Kuznetsov trace formula}
Let
\[
  S(a,b;c) = \sideset{}{^*}\sum_{d \bmod c} e\left(\frac{ad+b\bar{d}}{c}\right)
\]
be the classical Kloosterman sum. For any $m,n\geq1$, and any test function
$h(t)$ which is even and satisfies the following conditions:
\begin{itemize}
  \item [(1)] $h(t)$ is holomorphic in $|\Im(t)|\leq 1/2+\varepsilon$,
  \item [(2)] $h(t)\ll (1+|t|)^{-2-\varepsilon}$ in the above strip,
\end{itemize}
we have the following Kuznetsov formula (see, for example, \cite[Proposition 2.1]{Young2023}).
\begin{lemma}\label{lemma:KTF}
  For $m,n\geq1$,   we have
  \begin{equation*}
    \begin{split}
        {\sum_\phi}h(t_\phi)w_\phi \lambda_\phi(m)\lambda_\phi(n) +&\frac{1}{4\pi}\int_{-\infty}^{\infty}h(r)w(r)\tau_{ir}(m)\tau_{ir}(n)
        \dd r=\delta_{m,n}H
        + \sum_{c\geq1}\frac{S(m, n; c)}{c} \mathcal{J}\left(\frac{4\pi\sqrt{mn}}{c}\right),
    \end{split}
  \end{equation*}
  where $\sum_\phi$ denotes summation over the Hecke--Maass cusp forms, $\delta_{m,n}$ is the Kronecker symbol,
  $w_\phi=2/L(1,\sym^2\phi)$ is the harmonic Kuznetsov weight, with $w_\phi^{-1}\ll_{\varepsilon}(1+t_\phi)^{\varepsilon}$; $\tau_{ir}(n)$ is the Eisenstein Hecke eigenvalue; and $w(r)=4|\zeta(1+2ir)|^{-2}$,
  \begin{equation}\label{eqn:int_expression}
    \begin{split}
       H & = \frac{2}{\pi^2}\int_{0}^{\infty} h(r) \tanh(\pi r)r \dd r, \\
      \mathcal{J}(x) & = \frac{2i}{\pi} \int_{-\infty}^{\infty} J_{2ir}(x)\frac{h(r)r}{\cosh(\pi r)} \dd r, \\
    \end{split}
  \end{equation}
  and $J_\nu(x)$ is the standard $J$-Bessel function.
\end{lemma}

To deal with $\mathcal{J}(x)$, we will use the following lemma.
\begin{lemma}\label{lemma:J_property}
Let $K^\varepsilon\leq \Delta\leq K^{1-\varepsilon}$, and let
\begin{equation}\label{eqn:h_weight}
h(r)=\frac{r^2+1/4}{K^2}\Big(e^{-\frac{(r-K)^2}{\Delta^2}}+e^{-\frac{(r+K)^2}{\Delta^2}}\Big).
\end{equation}
Then $\mathcal{J}(x)$ is small unless
\begin{equation}\label{eqn:x>KDelta}
x\geq \Delta K^{1-\varepsilon}.
\end{equation}
Moreover, for $x$ satisfying \eqref{eqn:x>KDelta}, we have
\begin{equation}\label{eqn:J_asymptotic}
\mathcal{J}(x)=\sum_{\pm}\frac{\Delta K}{\sqrt{x}}e^{\pm ix}e^{i\phi(x)}I(x)+O(K^{-A}),
\end{equation}
where $I=I_{\pm, A}$ is a smooth function satisfying $I^{(j)}(x)\ll_{j, A}x^{-j}$ for $x\geq \Delta K^{1-\varepsilon}$,
and $\phi=\phi_\pm$ is a smooth function with an asymptotic formula
\begin{equation}
\phi(x)=c_1\frac{K^2}{x}+c_2\frac{K^4}{x^3}+\cdots.
\end{equation}
\end{lemma}
\begin{proof}
See \cite[Lemma 2.2]{Young2023}.
\end{proof}

\section{Integral mean of the $Z$-function}
In this section, we deal with the left side of the key inequality \eqref{eqn:Z-ineq}. We define $\mathcal{I}$ by the following integral of $Z(t, \sym^2\phi)$ with a smooth weight:
\begin{equation}\label{eqn:int_I}
    \mathcal{I}=\mathcal{I}(\sym^2\phi, T; V):=\int_{\mathbb{R}}V\Big(\frac{t}{T}\Big)Z(t, \sym^2\phi)\dd t,
\end{equation}
where $V\in \mathcal{C}_c^{\infty}(\mathbb{R}_{>0})$ is real-valued. We can reduce the upper bound of $\mathcal{I}$ to the following sum of analytic twists involving $\lambda_{\sym^2\phi}(n)$.
\begin{lemma}\label{lemma:I_bound}
    Let $K\geq 10$ be large, $K^{1+\varepsilon}\leq T$ and $K\leq t_\phi\leq 2K$. Then we have
    \begin{equation}\label{eqn:I_bound}
     \mathcal{I}\ll_{V, \varepsilon} T^{-\frac{1}{4}}\left|\sum_{n\asymp T^{3/2}}V_2\Big(\frac{n}{T^{3/2}}, \frac{t_\phi}{K}\Big)\lambda_{\sym^2\phi}(n)e^{ih_1(\xi_0)}
     \right|+O(T^{3/4+\varepsilon}),
    \end{equation}
    where  $V_2(x, y)$  is a $1$-inert function supported on $x, y\asymp 1$ and is independent of $\phi$. Here $\xi_0$ is the unique root satisfying
    $\xi_0\asymp 1$ and
    the equation
   \begin{equation}\label{eqn:xi_0}
    (T\xi_0)^3-4T\xi_0t_\phi^2-(2\pi)^3n^2=0,
   \end{equation}
   and
   $ h_1(\xi_0)=-\frac{3T\xi_0}{2}+t_\phi\log\frac{T\xi_0+2t_\phi}{T\xi_0-2t_\phi}$ which depends on $t_\phi$ and $n$.
\end{lemma}

\begin{proof}[Proof of Lemma \ref{lemma:I_bound}]
By Lemma \ref{lemma:AFE2} and the identity $V(n, -t, t_\phi)=\overline{V(n, t, t_\phi)}$, we have
\begin{equation}
\mathcal{I}=2\Re\left\{\int_{\mathbb{R}}V\Big(\frac{t}{T}\Big)\sum_{n\leq T^{3/2+\varepsilon}}\frac{\lambda_{\sym^2\phi}(n)}{n^{\frac{1}{2}+it}}V(n, t, t_\phi)e^{ih(t, t_\phi)-i3\pi/8}\dd t\right\}+O(T^{3/4+\varepsilon}).
\end{equation}
Exchanging the order of the $n$-sum and the $t$-integral,
\begin{equation}\label{eqn:Iboundbyn-sum}
\mathcal{I}\ll \left|\sum_{n\leq T^{3/2+\varepsilon}}\frac{\lambda_{\sym^2\phi}(n)}{n^{\frac{1}{2}}}
\int_{\mathbb{R}}V\Big(\frac{t}{T}\Big)V(n, t, t_\phi)e^{-i3\pi/8}e^{ih(t, t_\phi)-it\log n}\dd t
\right|+O(T^{3/4+\varepsilon})
\end{equation}
Let $V_1(n, \frac{t}{T}, \frac{t_\phi}{K})=V(\frac{t}{T})V(n, t, t_\phi)e^{-i3\pi/8}$. Changing variables $t=T\xi$, the above $t$-integral becomes
\[
T\int_{\mathbb{R}}V_1\Big(n, \xi, \frac{t_\phi}{K}\Big)e^{ih(T\xi, t_\phi)-iT\xi\log n}\dd \xi.
\]
Moreover, by \eqref{eqn:V-derivativebounds}, for $1\leq x\leq T^{3/2+\varepsilon}$,  $y\asymp 1$ and any integers $j_1, j_2, j_3\geq 0$,
\[
x^{j_1}\xi^{j_2}y^{j_3}\frac{\partial^{j_1}}{\partial x^{j_1}}\frac{\partial^{j_2}}{\partial \xi^{j_2}}\frac{\partial^{j_3}}{\partial y^{j_3}}V_1(x, \xi, y)
\ll_{j_1, j_2, j_3, V}1.
\]
Define the phase function by $h_1(\xi)=h(T\xi, t_\phi)-T\xi\log n$. Then we have
\begin{equation}
    h_1'(\xi)=-\frac{3T}{2}\log(2\pi)+\frac{T}{2}\log \Big(T\xi(T\xi+2t_\phi)(T\xi-2t_\phi)\Big)-T\log n,
\end{equation}
and for $\xi\asymp 1$ and any integer $j\geq 2$,
\begin{equation}
   | h_1^{(j)}(\xi)|\asymp_j T.
\end{equation}
We denote the stationary point of $h_1$ by $\xi_0$, i.e. $h_1'(\xi_0)=0$. Hence $\xi_0$ is the unique solution of
\begin{equation}\label{eqn:xi0}
    (T\xi_0)^3-4T\xi_0t_\phi^2-(2\pi)^3n^2=0,
\end{equation}
and
\begin{equation}\label{eqn:h1(xi0)}
    h_1(\xi_0)=-\frac{3T\xi_0}{2}+t_\phi\log\frac{T\xi_0+2t_\phi}{T\xi_0-{2t_\phi}}.
\end{equation}
Using Lemma \ref{lemma:Int_bound} and Lemma \ref{lemma:spl}, we see that the $\xi$-integral is small (say $\ll T^{-2027}$) unless $n\asymp T^{3/2}$, in which case, we have
\begin{equation}\label{eqn:int_xi}
\int_{\mathbb{R}}V_1\Big(n, \xi, \frac{t_\phi}{K}\Big)e^{ih(T\xi, t_\phi)-iT\xi\log n}\dd \xi=\frac{1}{\sqrt{T}}V_2\Big(\frac{n}{T^{3/2}}, \frac{t_\phi}{K}\Big)e^{ih_1(\xi_0)}+O(T^{-2027}),
\end{equation}
where $V_2$ is a uniformly $1$-inert function.
Truncating the $n$-sum to $n\asymp T^{3/2}$ and inserting the above asymptotic in \eqref{eqn:Iboundbyn-sum}, we have
\[
\mathcal{I}\ll T^{1/2}\left|\sum_{n\asymp T^{3/2}}V_2\Big(\frac{n}{T^{3/2}}, \frac{t_\phi}{K}\Big)\frac{\lambda_{\sym^2\phi}(n)}{\sqrt{n}}e^{ih_1(\xi_0)}
\right|+O(T^{3/4+\varepsilon}).
\]
Absorbing $(n/T^{3/2})^{-1/2}$ into $V_2$ completes the proof.
\end{proof}
The following lemma is used to separate the spectral parameter $t_\phi$ in \eqref{eqn:I_bound}.

\begin{lemma}\label{lemma:I_boundseparate}
Assume the hypotheses of Lemma \ref{lemma:I_bound}.
Then for $K^{1+\varepsilon}\leq T\leq K^{2-\varepsilon}$, we have
\begin{equation}\label{eqn:I_boundseparate}
|\mathcal{I}|^2\ll_{V, \varepsilon}  T^{-\frac{1}{2}}\int_{u\asymp \frac{K^2}{T}}\left|\sum_{n\asymp T^{3/2}}V_3\Big(\frac{n}{T^{3/2}}\Big)\lambda_{\sym^2\phi}(n) e^{-i3\pi n^{2/3}}n^{-iu}\right|^2\dd u+O(T^{3/2+\varepsilon}),
\end{equation}
where $V_3(x)$ is a fixed real-valued $1$-inert function, independent of $\phi$, supported on $x\asymp1$, and $V_3(x)=1$ on the support of $V_2(\cdot,t_\phi/K)$ for every $K\leq t_\phi\leq2K$.
\end{lemma}

\begin{proof}[Proof of Lemma \ref{lemma:I_boundseparate}]
Recall that $\xi_0=\xi_0(n,t_\phi)$ depends implicitly on $n$ and $t_\phi$ through \eqref{eqn:xi_0};
we write
\[
h_2(n, t_\phi)=h_1(\xi_0)+3\pi n^{2/3}.
\]
Differentiating \eqref{eqn:xi_0} with respect to $n$, we have
\[
\frac{\partial}{\partial n}(T\xi_0)=\frac{2(2\pi)^3n}{3(T\xi_0)^2-4t_\phi^2}=\frac{2T\xi_0((T\xi_0)^2-4t_\phi^2)}{n(3(T\xi_0)^2-4t_\phi^2)}.
\]
By \eqref{eqn:h1(xi0)}, it follows that
\begin{align}\label{eqn:h_2partialn}
\frac{\partial}{\partial n}h_2(n, t_\phi)=
2\pi n^{-1/3}+\frac{\partial}{\partial n}h_1(\xi_0)=
2\pi n^{-1/3}-\frac{3(T\xi_0)^2-4t_\phi^2}{2((T\xi_0)^2-4t_\phi^2)}\frac{\partial}{\partial n}(T\xi_0)
=\frac{2\pi n^{2/3}-T\xi_0}{n}.
\end{align}
Moreover, since $t_\phi\asymp K\ll T^{1-\varepsilon}$, we have $T\xi_0-2\pi n^{2/3}\asymp \frac{K^2}{T}$, and
\begin{align}\label{eqn:h_2partialn2}
\frac{\partial^2}{\partial n^2}h_2(n, t_\phi)
=\frac{(T\xi_0)^2(T\xi_0-2\pi n^{2/3})+\frac43t_\phi^2(3T\xi_0+2\pi n^{2/3})}{n^2(3(T\xi_0)^2-4t_\phi^2)}
\asymp\frac{K^2}{Tn^2}.
\end{align}
Repeated differentiation of \eqref{eqn:xi_0} and \eqref{eqn:h1(xi0)} gives
\begin{equation}\label{eqn:h_2partialn^j}
\frac{\partial^j}{\partial n^j}(T\xi_0)\ll_j\frac{T}{n^j},\qquad
\frac{\partial^j}{\partial n^j}h_2(n, t_\phi)\ll_j\frac{K^2}{Tn^j},
\qquad j\geq1.
\end{equation}
Define
\begin{equation}\label{eqn:V3-def}
\widetilde{V_2}(u, t_\phi)
=\frac{1}{2\pi}\int_0^\infty V_2\Big(y,\frac{t_\phi}{K}\Big)e^{ih_2(T^{3/2}y, t_\phi)}y^{iu}\frac{\dd y}{y}\rev{.}
\end{equation}
By Mellin inversion, we have
\begin{align}\label{eqn:MellinV2}
V_2\Big(\frac{n}{T^{3/2}},\frac{t_\phi}{K}\Big)
e^{ih_2(n, t_\phi)}=\int_{\mathbb R}\widetilde{V_2}(u, t_\phi)\Big(\frac{n}{T^{3/2}}\Big)^{-iu}\dd u.
\end{align}
The phase function in \eqref{eqn:V3-def} is $h_2(T^{3/2}y, t_\phi)+u\log y.$ By \eqref{eqn:h_2partialn} and \eqref{eqn:h_2partialn^j},
the derivative is given explicitly by
\begin{align*}
\frac{\partial}{\partial y}
\Big(h_2(T^{3/2}y,t_\phi)+u\log y\Big)
=T^{3/2}\frac{\partial h_2}{\partial n}(T^{3/2}y,t_\phi)
+\frac uy=\frac{u+2\pi T y^{2/3}-T\xi_0}{y},
\end{align*}
and for $y\asymp 1$ and any integer $j\geq2$,
\[
\frac{\partial^j}{\partial y^j}\Big(h_2(T^{3/2}y,t_\phi)+u\log y\Big)\ll_j\frac{K^2}{T}+|u|.
\]
By \eqref{eqn:xi_0}, for $y\asymp1$,
\[
T\xi_0-2\pi T y^{2/3}=\frac{4t_\phi^2T\xi_0}{(T\xi_0)^2+2\pi T y^{2/3}T\xi_0+4\pi^2T^2y^{4/3}}
\asymp\frac{K^2}{T}.
\]
Note that if $u\not\asymp\frac{K^2}{T}$, $|\frac{\partial}{\partial y}
(h_2(T^{3/2}y,t_\phi)+u\log y)|\gg \frac{K^2}{T}+|u|.$
Lemma \ref{lemma:Int_bound} gives
\[
\widetilde{V_2}(u,t_\phi)\ll_m\Big(\frac{K^2}{T}+|u|\Big)^{-m}, \qquad \text{ for } u\not\asymp\frac{K^2}{T},
\]
for every integer $m\geq1$. Since $T\leq K^{2-\varepsilon}$, taking $m$ sufficiently large in terms of $A$ and $\varepsilon$,
we obtain
\begin{equation}\label{eqn:V3bound1}
\widetilde{V_2}(u,t_\phi)\ll_{A,\varepsilon}T^{-A}(1+|u|)^{-2},  \qquad u\not\asymp\frac{K^2}{T}.
\end{equation}
For $u\asymp K^2/T$, a stationary point $y_0\asymp1$ satisfies
\[
u+2\pi Ty_0^{2/3}-T\xi_0=0,
\]
where $\xi_0$ is evaluated at $n=T^{3/2}y_0$.
By \eqref{eqn:xi_0} and \eqref{eqn:h_2partialn},
\[
\frac{\partial^2}{\partial y^2}\Big(h_2(T^{3/2}y,t_\phi)+u\log y\Big)\Big|_{y=y_0}
=\frac{2u}{3y_0^2}\frac{(T\xi_0-u)\bigl(3(T\xi_0)^2-u^2\bigr)}{T\xi_0\bigl(3(T\xi_0)^2-4t_\phi^2\bigr)}
\asymp \frac{K^2}{T}.
\]
By Lemma \ref{lemma:spl}, we obtain
\begin{equation}\label{eqn:V3bound2}
\widetilde{V_2}(u,t_\phi)\ll \frac{\sqrt{T}}{K}, \qquad \text{ for } u\asymp \frac{K^2}{T}.
\end{equation}
By \eqref{eqn:MellinV2}, exchanging the order of summation and integration and then using \eqref{eqn:V3bound1}, we obtain
\begin{align*}
\sum_{n\asymp T^{3/2}}
V_2\Big(\frac{n}{T^{3/2}},\frac{t_\phi}{K}\Big)
&\lambda_{\sym^2\phi}(n)e^{ih_1(\xi_0)}
=\int_{\mathbb R}\widetilde{V_2}(u,t_\phi)T^{3iu/2}
\sum_{n\asymp T^{3/2}}V_3\Big(\frac{n}{T^{3/2}}\Big)
\lambda_{\sym^2\phi}(n)e^{-3\pi i n^{2/3}}n^{-iu}\dd u\\
&=\int_{u\asymp K^2/T}\widetilde{V_2}(u,t_\phi)T^{3iu/2}
\sum_{n\asymp T^{3/2}}V_3\Big(\frac{n}{T^{3/2}}\Big)
\lambda_{\sym^2\phi}(n)e^{-3\pi i n^{2/3}}n^{-iu}\dd u
+O_{A,\varepsilon}(T^{-A}),
\end{align*}
where $V_3$ is chosen as in the statement, and the fixed range $n\asymp T^{3/2}$ covers its entire support.
Applying Lemma \ref{lemma:I_bound} with a smaller $\varepsilon$, and then using the Cauchy--Schwarz inequality and \eqref{eqn:V3bound2}, we have
\begin{align*}
|\mathcal I|^2&\ll T^{-\frac{1}{2}}\left|\sum_{n\asymp T^{3/2}}
V_2\Big(\frac{n}{T^{3/2}},\frac{t_\phi}{K}\Big)
\lambda_{\sym^2\phi}(n)e^{ih_1(\xi_0)}\right|^2+O(T^{3/2+\varepsilon})\\
&\ll T^{-\frac{1}{2}}\left(\int_{u\asymp K^2/T}|\widetilde{V_2}(u,t_\phi)|^2\dd u\right)
\int_{u\asymp K^2/T}
\left|\sum_{n\asymp T^{3/2}}V_3\Big(\frac{n}{T^{3/2}}\Big)
\lambda_{\sym^2\phi}(n)e^{-3\pi i n^{2/3}}n^{-iu}\right|^2\dd u
+O(T^{3/2+\varepsilon})\\
&\ll T^{-\frac{1}{2}} \int_{u\asymp K^2/T}
\left|\sum_{n\asymp T^{3/2}}V_3\Big(\frac{n}{T^{3/2}}\Big)
\lambda_{\sym^2\phi}(n)e^{-3\pi i n^{2/3}}n^{-iu}\right|^2\dd u
+O(T^{3/2+\varepsilon}).
\end{align*}
This implies \eqref{eqn:I_boundseparate} and completes the proof.
\end{proof}

\section{Second moment for the mean value of twisted $\rm GL(3)$ coefficients}\label{section:2m_GL3}
In this section, we give the proof of Proposition \ref{theorem:2m_GL3}.
When $K\leq T^\varepsilon$, Proposition \ref{theorem:2m_GL3} can be simply obtained by using Weyl's law, \eqref{eqn:RSonaverage} and the Cauchy--Schwarz inequality.
Therefore, we may assume $K\geq T^\varepsilon$.
By \eqref{eqn:DirichletCoefficient}, it can be reduced to bounding the following second moment for twisted $\rm GL(2)$ coefficients at squares.
\begin{lemma}\label{lemma:2m_GL2square}
Let $T, M, K, Y\geq 1$ with $T^{\varepsilon}\leq K \leq T^{1-\varepsilon}$, $M\leq T^{2-\varepsilon}$ and $Y\leq T^{1-\varepsilon}$.
Let $W$ be a smooth function with compact support in $\mathbb{R}_{>0}$ and satisfying $x^{j}W^{(j)}(x)\ll_{W, j}1$ for any fixed integer $j\geq 0$.
Then for any fixed $\alpha\in(0, 1)$, we have
\begin{equation*}
    \sum_{K\leq t_\phi\leq 2K}\int_{Y}^{2Y}
    \Big|\sum_{m\geq 1}W\Big(\frac{m}{M}\Big)\lambda_{\phi}(m^2) \exp\Big(iT\bigl(\frac{m}{M}\bigr)^{\alpha}\Big)m^{iy}\Big|^2\dd y
    \ll_{W, \alpha, \varepsilon} T^{\varepsilon}\Big(YMK^2+ YM^2+\frac{TM^3}{K^2}\Big).
\end{equation*}
\end{lemma}
We first prove Lemma \ref{lemma:2m_GL2square} and then use it to prove Proposition \ref{theorem:2m_GL3}.
\subsection{Applying the trace formula}
Let $h$ be the weight function in \eqref{eqn:h_weight} with $\Delta=K^{1-\varepsilon}$ and
$\psi(x, y)=\frac{1}{2\pi}(x^{\alpha}+\frac{y}{T}\log x).$
By covering the interval $[K, 2K]$ with $O(K^{\varepsilon})$ subintervals of the form $[K', K'+\Delta]$ with $K\leq K'\leq 2K$,
and using $w_\phi^{-1}\ll_\varepsilon(1+t_\phi)^\varepsilon$, to prove Lemma \ref{lemma:2m_GL2square}, it suffices to give the same bound for
\begin{equation*}
\mS=\mS(K, Y, M, T):=\int_{-\infty}^{+\infty}W_1\left(\frac{y}{Y}\right)\sum_{\phi}h(t_\phi)w_\phi
    \left|\sum_{m\geq 1}W\Big(\frac{m}{M}\Big)\lambda_{\phi}(m^2) e\Big(T\psi\bigl(\frac{m}{M}, y\bigr)\Big)\right|^2\dd y,
\end{equation*}
where $W_1$ is a smooth nonnegative function supported on $[1/3, 3]$ and satisfying $W_1(x)=1$ for $x\in [1,2]$ and $x^{j}W_1^{(j)}(x)\ll_j 1$ for any integer $j\geq 0.$
Let the corresponding continuous spectrum be
\begin{align*}
\mathcal{E}= \mathcal{E}(K, Y, M, T):=\frac{1}{4\pi}\int_{-\infty}^{+\infty}W_1\left(\frac{y}{Y}\right)\int_{-\infty}^{\infty} h(r)w(r)
 \Big|\sum_{m\geq 1}W\Big(\frac{m}{M}\Big)\tau_{ir}(m^2)e\Big(T\psi\bigl(\frac{m}{M}, y\bigr)\Big)\Big|^2\dd r \dd y.
\end{align*}
Expanding the square and applying the trace formula, we get
\begin{equation}
\mS+\mathcal{E}=\mathcal{D}+\mathscr{O},
\end{equation}
where
\begin{equation}
\mathcal{D}= \mathcal{D}(K, Y, M, T)
   :=\int_{-\infty}^{+\infty}W_1\left(\frac{y}{Y}\right)\sum_{m\geq 1}\frac{2}{\pi^2}\left|W(\frac{m}{M})\right|^2\int_{0}^{\infty} h(r) \tanh(\pi r)r \,\dd r\dd y,
\end{equation}
and
\begin{equation}\label{eqn:totaloff=}
\mathscr{O}= \mathscr{O}(K, Y, M, T)
:=\int_{-\infty}^{+\infty}W_1\left(\frac{y}{Y}\right)\mathscr{O}(K, y, M, T)\, \dd y
\end{equation}
with
\[
 \mathscr{O}(K, y, M, T):=\sum_{m_1\geq 1}\sum_{m_2\geq 1}W\Big(\frac{m_1}{M}\Big)\overline{W}\Big(\frac{m_2}{M}\Big)
        e\Big(T(\psi(\frac{m_1}{M}, y)-\psi(\frac{m_2}{M}, y))\Big)
        \sum_{c\geq 1}\frac{S(m_1^2, m_2^2; c)}{c} \mathcal{J}\left(\frac{4\pi m_1m_2}{c}\right).
\]
The total diagonal contribution $\mathcal{D}$ is at most $O(YMK^{2+\varepsilon})$. Since $\mathcal{E}\geq0$, we have $\mS\leq\mathcal D+|\mathscr O|$.
Hence it suffices to show
\begin{equation}\label{eqn:GoalBoundOff}
\mathscr{O}\ll T^\varepsilon\Big( YM^2+\frac{TM^3}{K^2}\Big).
\end{equation}

\subsection{Applying Poisson summation to the $m_1, m_2$-sums}
If $M\leq K^{1-2\varepsilon}$, then $\frac{4\pi m_1m_2}{c}\ll M^2\leq K^{2-4\varepsilon}$. By Lemma \ref{lemma:J_property},
the total off-diagonal contribution  $\mathscr{O}$ is small.
Therefore it is enough to assume $K^{1-2\varepsilon}\leq M$.
Using the asymptotic formula \eqref{eqn:J_asymptotic}, we have
\begin{multline}
        \mathscr{O}(K, y, M, T)=K\Delta\sum_{\pm}\sum_{m_1\geq 1}\sum_{m_2\geq 1}W\Big(\frac{m_1}{M}\Big)\overline{W}\Big(\frac{m_2}{M}\Big)
        e\Big(T(\psi(\frac{m_1}{M}, y)-\psi(\frac{m_2}{M}, y))\Big)\\
        \sum_{1\leq c\ll M^2K^{-2+2\varepsilon}}
        \frac{S(m_1^2, m_2^2; c)e(\pm\frac{2m_1m_2}{c})}{\sqrt{4\pi m_1m_2c}}e^{i\phi(\frac{4\pi m_1m_2}{c})}I(\frac{4\pi m_1m_2}{c})+O(K^{-A}),
\end{multline}
where $\Delta=K^{1-\varepsilon}.$
Taking a smooth dyadic partition $\sum_{X:\text{dyadic}}W_2(\frac{x}{X})=1$, where $W_2$ is a smooth function supported on $(1/2, 2)$, and setting $x=\frac{4\pi m_1m_2}{c}\ll M^2$, we have
\begin{equation}\label{eqn:ODudyadic}
\mathscr{O}(K, y, M, T)=\frac{ K^2}{M^2} \sum_{K^{2-2\varepsilon}\ll X\ll M^{2}\atop X: \text{dyadic}}\sqrt{X}\mathscr{O}_X(y)+O(K^{-A}),
\end{equation}
where
\begin{multline}
       \mathscr{O}_X(y)=\sum_{\pm}\sum_{m_1\geq 1}\sum_{m_2\geq 1}W\Big(\frac{m_1}{M}\Big)\overline{W}\Big(\frac{m_2}{M}\Big)
        e\Big(T(\psi(\frac{m_1}{M}, y)-\psi(\frac{m_2}{M}, y))\Big)\\
        \times
        \sum_{c\asymp M^2/X}S(m_1^2, m_2^2; c)e\Big(\pm\frac{2m_1m_2}{c}\Big)e^{i\phi(\frac{4\pi m_1m_2}{c})}W_2\Big(\frac{4\pi m_1m_2}{cX}\Big).
\end{multline}
Here we use the identity
\[
\frac{1}{\sqrt{4\pi m_1m_2c}}
=\frac{\sqrt X}{4\pi M^2}
\left(\frac{m_1}{M}\right)^{-1}
\left(\frac{m_2}{M}\right)^{-1}
\left(\frac{x}{X}\right)^{1/2}.
\]
We replace $W(x)$ by $x^{-1}W(x)$ and absorb
$\frac{\Delta}{4\pi K}(x/X)^{1/2}I(x)$ into $W_2(x/X)$, denoting the resulting weights again by $W$ and $W_2$. Their derivatives are bounded uniformly.
Applying Mellin inversion to $e^{i\phi(x)}W_2(\frac{x}{X})$, we get
\begin{equation*}
e^{i\phi(x)}W_2\Big(\frac{x}{X}\Big)=\frac{1}{2\pi i}\int_{(\sigma)}G_X(s)x^{-s}\dd s,
\quad
G_X(s)=\int_{0}^{\infty}e^{i\phi(x)}W_2\Big(\frac{x}{X}\Big)x^{s-1}\dd x.
\end{equation*}
By \cite[Lemma 3.2]{Young2023}, $G_X(s)$ is analytic on $\mathbb{C}$ and
\begin{equation}
G_X(\sigma+it)\ll_{\sigma, A, \varepsilon}\frac{X^{\sigma}}{\sqrt{P}}\left(1+\frac{|t|}{PK^\varepsilon}\right)^{-A},
\end{equation}
where $P=1+\frac{K^2}{X}$ which is $O(K^{\varepsilon})$ under $K^{2-2\varepsilon}\ll X\ll M^2$. Therefore, taking $\Re(s)=\sigma=0$, we have
\begin{multline}\label{eqn:O_separatebound}
        \mathscr{O}_X(y)=\sum_{\pm}\sum_{m_1\geq 1}\sum_{m_2\geq 1}W\Big(\frac{m_1}{M}\Big)\overline{W}\Big(\frac{m_2}{M}\Big)
        e\Big(T(\psi(\frac{m_1}{M}, y)-\psi(\frac{m_2}{M}, y))\Big)\\
        \quad\times\sum_{c\asymp M^2/X}S(m_1^2, m_2^2; c)e\Big(\pm\frac{2m_1m_2}{c}\Big)
        \int_{|t|\ll K^{\varepsilon}}G_X(it)\Big(\frac{4\pi m_1m_2}{c}\Big)^{-it}\frac{\dd t}{2\pi}
        +O(K^{-A}).
\end{multline}
By \eqref{eqn:totaloff=} and \eqref{eqn:ODudyadic}, we have
\begin{equation}\label{eqn:ODboundbyOD_X}
|\mathscr{O}|\ll \frac{ K^2}{M^2} \sum_{K^{2-2\varepsilon}\ll X\ll M^{2}\atop X: \text{dyadic}}
\sqrt X\left|\int_{-\infty}^{+\infty}W_1\left(\frac{y}{Y}\right)\mathscr{O}_X(y)\, \dd y\right|
+O(T^{-2027}).
\end{equation}
By \eqref{eqn:O_separatebound}, taking the supremum of the absolute value of the integrand over $t$ and the two signs $\pm$, we have
\begin{multline}
\int_{-\infty}^{+\infty}W_1\left(\frac{y}{Y}\right)\mathscr{O}_X(y)\, \dd y
        \ll K^{\varepsilon}\sup_{|t|\ll K^{\varepsilon}\atop \pm}
        \left|\int_{-\infty}^{+\infty}W_1\Big(\frac{y}{Y}\Big)
        \sum_{m_1\geq 1}\sum_{m_2\geq 1}W_+\Big(\frac{m_1}{M}\Big)\overline{W_{-}}\Big(\frac{m_2}{M}\Big)
        \right.\\   \left.\cdot\,
        e\Big(T(\psi(\frac{m_1}{M}, y)-\psi(\frac{m_2}{M}, y))\Big)
        \sum_{c\asymp M^2/X}S(m_1^2, m_2^2; c)e\Big(\pm\frac{2m_1m_2}{c}\Big)c^{it}\,
        \dd y
        \right|+O(K^{-A}),
\end{multline}
where $W_+(x)=W(x)x^{-it}$ and $W_-(x)=W(x)x^{it}$ depend on $t$ and satisfy $x^{j}W_{\pm}^{(j)}(x)\ll_{W, j} K^{j\varepsilon}$.
Applying the Poisson summation formula to the $m_1, m_2$-sums, we have
\begin{multline}\label{eqn:ODXpoisson}
    \int_{-\infty}^{+\infty}W_1\left(\frac{y}{Y}\right)\mathscr{O}_X(y)\, \dd y
        \ll
        K^{\varepsilon}\sup_{|t|\ll K^{\varepsilon}\atop \pm}\\
        \left|\sum_{c\asymp M^2/X}\frac{c^{it}}{c^2}
        \int_{-\infty}^{+\infty}W_1\Big(\frac{y}{Y}\Big)
        \sum_{n_1\in \mathbb{Z}}\sum_{n_2\in\mathbb{Z}}\Upsilon_+(n_1, y, c)\overline{\Upsilon_-(n_2, y, c)}K_{\pm}(n_1,n_2; c)\dd y
        \right|
        +O(K^{-A}),
\end{multline}
where
\begin{equation}\label{eqn:Upsilon}
\Upsilon_{\pm}(n, y, c):=\int_{\mathbb{R}}W_{\pm}\left(\frac{x}{M}\right)e\Big(T\psi(\frac{x}{M}, y)-\frac{nx}{c}\Big)\dd x,
\end{equation}
and
\begin{equation}\label{eqn:K(n_1,n_2;c)}
K_{\pm}(n_1,n_2; c):=\sum_{x\bmod c}\sum_{y\bmod c}S(x^2, y^2; c)e\Big(\pm\frac{2xy}{c}+\frac{xn_1}{c}-\frac{yn_2}{c}\Big).
\end{equation}
Exchanging the order of the $n_1, n_2$-sums and the $y$-integral and taking the absolute values,
\begin{equation}\label{eqn:ODX_J}
 \int_{-\infty}^{+\infty}W_1\left(\frac{y}{Y}\right)\mathscr{O}_X(y)\, \dd y
 \ll K^{\varepsilon}\sup_{|t|\ll K^{\varepsilon}}
        \sum_{c\asymp \frac{M^2}{X}}\frac{1}{c^2}
        \sum_{n_1\in \mathbb{Z}}\sum_{n_2\in\mathbb{Z}}\Big(\max_{\pm}|K_{\pm}(n_1,n_2; c)|\Big)\big|\mathfrak{J}(n_1, n_2, c, T, M)\big|
        +O(K^{-A}),
\end{equation}
where
\begin{equation}\label{eqn:mathfrakJ}
\mathfrak{J}(n_1, n_2, c, T, M)=\int_{-\infty}^{+\infty}W_1\Big(\frac{y}{Y}\Big)\Upsilon_+(n_1, y, c)\overline{\Upsilon_-(n_2, y, c)}\,\dd y.
\end{equation}
The dependence on $t$ is suppressed in the notation, and all ensuing estimates are uniform for $|t|\ll K^\varepsilon$.
\subsection{Estimates of integrals}
\begin{lemma}\label{lemma:Upsilon}
Let $\Upsilon_{\pm}(n, y, c)$ be defined in \eqref{eqn:Upsilon}, with $y\asymp Y$. Then we have
$$\Upsilon_{\pm}(n, y, c)\ll T^{-A}(1+|n|)^{-2}$$
for any $A>0$ unless $n\asymp \frac{cT}{M}$ and $n>0$, in which case
\begin{multline*}
\Upsilon_{\pm}(n, y, c)=\frac{M}{\sqrt{T}}W_{1, \pm}\Big(\frac{nM}{cT},\frac{y}{Y}\Big)
e\Big(\frac{(1-\alpha)T}{2\pi B_1}-\frac{y}{2\pi\alpha}\log B_1-\frac{y}{2\pi}\\
+
\sum_{1\leq j\leq J-1}\Big(\frac{T}{B_1}d_{j, \alpha}+yd'_{j, \alpha}\Big)(B_1B_2)^{j}
+O_{J, \alpha}\big(T(B_1B_2)^{J}\big)\Big)+O(T^{-A}),
\end{multline*}
where $W_{1,\pm}$ is a $K^{\varepsilon}$-inert function, uniformly for $|t|\ll K^{\varepsilon}$, $J\geq3$ is a fixed integer, and
\[
B_1=\left(\frac{2\pi nM}{\alpha cT}\right)^{\frac{\alpha}{1-\alpha}},
\qquad B_2=\frac{y}{\alpha T}.
\]
The coefficients $d_{j, \alpha}$ and $d_{j, \alpha}'$ are constants depending on $\alpha$ and index $j$,
$d_{1, \alpha}=\frac{\alpha}{2\pi}$,
$d_{2, \alpha}=-\frac{\alpha}{4\pi(1-\alpha)}$,
$d_{1, \alpha}'=\frac{1}{2\pi(1-\alpha)}$,
$d_{2, \alpha}'=-\frac{\alpha+1}{4\pi(1-\alpha)^2}$.
\end{lemma}
\begin{proof}
Changing variable $x=M\eta$ in \eqref{eqn:Upsilon}, we have
\begin{equation*}
\Upsilon_{\pm}(n, y, c)=M\int_{\mathbb{R}}W_{\pm}\left(\eta\right)e^{i(T\eta^{\alpha}+y\log \eta-\frac{2\pi nM\eta}{c})}\dd \eta.
\end{equation*}
Let $h_3$ be the phase function $h_3(\eta)=T\eta^{\alpha}+y\log \eta-\frac{2\pi nM\eta}{c}$ satisfying
\begin{equation*}
h_3 '(\eta)=\alpha T\eta^{\alpha-1}+ \frac{y}{\eta}-\frac{2\pi nM}{c},\quad
|h_3^{(j)}(\eta)|\asymp_{j, \alpha} T,\quad \text{for}\quad j\geq 2.
\end{equation*}
Note that $y\asymp Y\ll T^{1-\varepsilon}.$
If $n\asymp \frac{cT}{M}$ and $n>0$, the unique positive stationary point exists.
Otherwise repeated integration by parts gives $\Upsilon_\pm(n,y,c)\ll T^{-A}(1+|n|)^{-2}$, using $c\ll M^2$ and $M\leq T^2$.
Suppose that $n\asymp \frac{cT}{M}$ and $n>0$,
we denote the stationary point by $\eta_0$ which satisfies $h_3'(\eta_0)=0$, i.e.
\begin{equation}\label{eqn:eta0}
\eta_0^{\alpha}-2\pi\frac{nM}{\alpha cT}\eta_0+\frac{y}{\alpha T}=0.
\end{equation}
Then by Lemma \ref{lemma:spl} we have
\begin{equation}
\Upsilon_\pm(n, y, c)=\frac{M}{\sqrt{T}}e^{i h_3(\eta_0)}W_{1,\pm}\Big(\frac{nM}{cT},\frac{y}{Y}\Big)+O(T^{-A}).
\end{equation}
Here $W_{1,\pm}$ is $K^\varepsilon$-inert by the corresponding derivative bounds for $W_\pm$ and Lemma \ref{lemma:spl}; the stationary-phase parameter is $T/K^{2\varepsilon}$, a positive power of $T$. The weight can vanish when the stationary point lies outside the support.
With $B_1\asymp1$ and $B_2\ll T^{-\varepsilon}$ as above, \eqref{eqn:eta0} becomes
\begin{equation}
(\eta_0B_1^{1/\alpha})^{\alpha}-\eta_0B_1^{1/\alpha}+B_1B_2=0.
\end{equation}
By induction on the implicit expansion, we have
\begin{equation}
\eta_0B_1^{1/\alpha}=1+\sum_{1\leq j\leq J-1}c_{j, \alpha}(B_1B_2)^{j}
+O_{J, \alpha}\big((B_1B_2)^{J}\big),
\end{equation}
where $c_{j, \alpha}$ is a constant depending on $\alpha$ and index $j$, $c_{1, \alpha}=\frac{1}{1-\alpha}$, $c_{2, \alpha}=-\frac{\alpha}{2(\alpha-1)^2}$.
Therefore, the stationary point $\eta_0$ has the following expansion
\begin{equation}\label{eqn:eta0_expansion}
\eta_0=B_1^{-1/\alpha}\left(1+\frac{B_1B_2}{1-\alpha}
-\frac{\alpha(B_1B_2)^2}{2(\alpha-1)^2}+
\sum_{3\leq j\leq J-1}c_{j, \alpha}(B_1B_2)^{j}\right)
+O_{J, \alpha}\left(B_1^{-1/\alpha}(B_1B_2)^{J}\right).
\end{equation}
By \eqref{eqn:eta0} and \eqref{eqn:eta0_expansion}, we have
\begin{align*}
\frac{h_3(\eta_0)}{2\pi}
&=\frac{T}{2\pi}\eta_0^{\alpha}+\frac{y}{2\pi}\log \eta_0-\frac{nM\eta_0}{c}
=(1-\alpha)\frac{T}{2\pi}\eta_0^{\alpha}+\frac{y}{2\pi}\log \frac{\eta_0}{e}\\
&=\frac{(1-\alpha)T}{2\pi B_1}
\left(1+\sum_{1\leq j\leq J-1}c_{j, \alpha}(B_1B_2)^{j}
+O_{J, \alpha}\big((B_1B_2)^{J}\big)\right)^{\alpha}
-\frac{y}{2\pi\alpha}\log B_1-\frac{y}{2\pi}\\
&\hspace{20em}+\frac{y}{2\pi}\log\left(1+\sum_{1\leq j\leq J-1}c_{j, \alpha}(B_1B_2)^{j}
+O_{J, \alpha}\big((B_1B_2)^{J}\big)\right)\\
&=\frac{(1-\alpha)T}{2\pi B_1}-\frac{y}{2\pi\alpha}\log B_1-\frac{y}{2\pi}+\sum_{1\leq j\leq J-1}\Big(\frac{T}{B_1}d_{j, \alpha}+yd'_{j, \alpha}\Big)(B_1B_2)^{j}
+O_{J, \alpha}\big(T(B_1B_2)^{J}\big),
\end{align*}
where $d_{j, \alpha}$ and $d_{j, \alpha}'$ are constants depending on $\alpha$ and $j$,
$d_{1, \alpha}=\frac{\alpha}{2\pi}$,
$d_{2, \alpha}=-\frac{\alpha}{4\pi(1-\alpha)}$,
$d_{1, \alpha}'=\frac{1}{2\pi(1-\alpha)}$,
$d_{2, \alpha}'=-\frac{\alpha+1}{4\pi(1-\alpha)^2}$.
This finishes the proof of Lemma \ref{lemma:Upsilon}.
\end{proof}

\begin{lemma}\label{lemma:mathfrakJ}
Let $\mathfrak{J}(n_1, n_2, c, T, M)$ be given by \eqref{eqn:mathfrakJ}. Then, for $\alpha \in(0, 1)$, we have
$$\mathfrak{J}(n_1, n_2, c, T, M)\ll T^{-A}$$
for any $A>0$, uniformly for $|t|\ll K^\varepsilon$, unless
\begin{equation*}
n_1\asymp \frac{cT}{M}, \quad n_2\asymp \frac{cT}{M}, \quad
|n_1-n_2|\ll \frac{cT^{1+\varepsilon}}{MY},
\end{equation*}
in which case, we have
\begin{equation*}
\mathfrak{J}(n_1, n_2, c, T, M)\ll \frac{YM^2}{T}.
\end{equation*}
\end{lemma}
\begin{proof}
By using Lemma \ref{lemma:Upsilon}, we see that
$$\mathfrak{J}(n_1, n_2, c, T, M)\ll T^{-A}$$
unless $n_1\asymp \frac{cT}{M}$ and $n_2\asymp \frac{cT}{M}$.
In this case, we have
\begin{equation*}
\mathfrak{J}(n_1, n_2, c, T, M)
=\frac{M^2}{T}\int_{-\infty}^{+\infty}W_1\Big(\frac{y}{Y}\Big)
W_{1,+}\Big(\frac{n_1M}{cT},\frac{y}{Y}\Big)
\overline{W_{1,-}\Big(\frac{n_2M}{cT},\frac{y}{Y}\Big)} e\big(h_4(y,n_1,n_2)\big)\dd y+O(T^{-A}),
\end{equation*}
where
\begin{multline*}
h_4(y,n_1,n_2)=\frac{(1-\alpha)T}{2\pi}\left(\frac{1}{B_1(n_1)}-\frac{1}{B_1(n_2)}\right)
-\frac{y}{2\pi\alpha}\log\frac{B_1(n_1)}{B_1(n_2)}\\
+T\sum_{1\leq j\leq J-1}d_{j,\alpha}
\big(B_1(n_1)^{j-1}-B_1(n_2)^{j-1}\big)B_2^j\\+y\sum_{1\leq j\leq J-1}d'_{j,\alpha}
\big(B_1(n_1)^j-B_1(n_2)^j\big)B_2^j\\
\quad+O_{J,\alpha}\Big(T(B_1(n_1)B_2)^J+T(B_1(n_2)B_2)^J\Big),
\end{multline*}
with $B_1(n)=(2\pi nM/(\alpha cT))^{\alpha/(1-\alpha)}$ and $B_2=y/(\alpha T)$ as in Lemma \ref{lemma:Upsilon}.
Note that $B_1(n_1)\asymp1$, $B_1(n_2)\asymp1$ and $B_2\asymp Y/T\ll T^{-\varepsilon}$.
Taking $J$ sufficiently large in terms of $A,\alpha,\varepsilon$, we have
\begin{equation}
h_4(y, n_1,n_2)=h_{4, J}(y, n_1,n_2)+O_{J, \alpha, A}(T^{-A}),
\end{equation}
where $h_{4, J}(y, n_1,n_2)$ is the finite sum in the above expansion for $h_4(y, n_1,n_2)$. Thus
\begin{multline}
\mathfrak{J}(n_1, n_2, c, T, M)=
\frac{M^2}{T}\int_{-\infty}^{+\infty}W_1\Big(\frac{y}{Y}\Big)
W_{1,+}\Big(\frac{n_1M}{cT},\frac{y}{Y}\Big)
\overline{W_{1,-}\Big(\frac{n_2M}{cT},\frac{y}{Y}\Big)}\\
\cdot e\big(h_{4,J}(y,n_1,n_2)\big)\dd y+O(T^{-A}).
\end{multline}
Changing variable $y=Y\xi$, we have
\begin{multline}\label{eqn:intJapproximate}
\mathfrak{J}(n_1, n_2, c, T, M)=
\frac{YM^2}{T}\int_{-\infty}^{+\infty}W_1(\xi)
W_{1,+}\Big(\frac{n_1M}{cT},\xi\Big)
\overline{W_{1,-}\Big(\frac{n_2M}{cT},\xi\Big)}\\
\cdot e\big(h_{4,J}(Y\xi,n_1,n_2)\big)\dd\xi+O(T^{-A}).
\end{multline}
The derivatives of the phase function are
\begin{align*}
\frac{\partial}{\partial\xi}h_{4,J}(Y\xi,n_1,n_2)
&=-\frac{Y}{2\pi\alpha}\log\frac{B_1(n_1)}{B_1(n_2)}+Y\sum_{1\leq j\leq J-1}\frac{j d_{j,\alpha}}{\alpha}
\big(B_1(n_1)^{j-1}-B_1(n_2)^{j-1}\big)
\Big(\frac{Y\xi}{\alpha T}\Big)^{j-1}\\
&\hspace{15em}+Y\sum_{1\leq j\leq J-1}(j+1)d'_{j,\alpha}
\big(B_1(n_1)^j-B_1(n_2)^j\big)
\Big(\frac{Y\xi}{\alpha T}\Big)^j\\
&=-\frac{Y}{2\pi\alpha}\log\frac{B_1(n_1)}{B_1(n_2)}+Y\sum_{1\leq j\leq J-1}\Tilde d_{j,\alpha}
\big(B_1(n_1)^j-B_1(n_2)^j\big)
\Big(\frac{Y\xi}{\alpha T}\Big)^j,
\end{align*}
and for $k\geq 2$,
\begin{equation*}
\frac{\partial^k}{\partial\xi^k}h_{4,J}(Y\xi,n_1,n_2)
=\frac{Y^k}{T^{k-1}}
\sum_{k-1\leq j\leq J-1}
\frac{\Tilde d_{j,\alpha}\,j(j-1)\cdots(j-k+2)}{\alpha^{k-1}}\big(B_1(n_1)^j-B_1(n_2)^j\big)
\Big(\frac{Y\xi}{\alpha T}\Big)^{j-k+1},
\end{equation*}
where
\[
\Tilde d_{j,\alpha}=(j+1)\Big(\frac{d_{j+1,\alpha}}{\alpha}+d'_{j,\alpha}\Big)
\quad(1\leq j\leq J-2),\qquad
\Tilde d_{J-1,\alpha}=Jd'_{J-1,\alpha}.
\]
In particular, $\Tilde d_{1,\alpha}=1/(2\pi(1-\alpha))\neq0$ for $\alpha\in(0,1)$.
Thus by the mean value theorem, for $n_1\neq n_2$, we have
\begin{equation*}
\left|\frac{\partial}{\partial\xi}h_{4,J}(Y\xi,n_1,n_2)\right|
\asymp_{\alpha}Y|B_1(n_1)-B_1(n_2)|
\asymp_{\alpha}Y\frac{M|n_1-n_2|}{cT},
\end{equation*}
and
\begin{equation*}
\begin{split}
\left|\frac{\partial^2}{\partial\xi^2}h_{4,J}(Y\xi,n_1,n_2)\right|
&\asymp_{\alpha}\frac{Y^2}{T}\frac{M|n_1-n_2|}{cT},\\
\left|\frac{\partial^k}{\partial\xi^k}h_{4,J}(Y\xi,n_1,n_2)\right|
&\ll_{k,J,\alpha}\frac{Y^k}{T^{k-1}}\frac{M|n_1-n_2|}{cT},  \qquad(k\geq2).
\end{split}
\end{equation*}
Thus if $Y\frac{M|n_1-n_2|}{cT}\gg T^{\varepsilon}$,
applying Lemma \ref{lemma:Int_bound} with $X=1$, $V={K^{-\varepsilon}}$, $R=Y\frac{M|n_1-n_2|}{cT}$, its parameter $Y=\frac{M|n_1-n_2|}{c}$ and $Q=\frac{T}{Y}$ to \eqref{eqn:intJapproximate}
we have  $\mathfrak{J}(n_1, n_2, c, T, M)\ll T^{-A}$.
Otherwise, we have the trivial bound $\mathfrak{J}(n_1, n_2, c, T, M)\ll \frac{YM^2}{T}$ by Lemma \ref{lemma:Upsilon}.
This completes the proof of Lemma \ref{lemma:mathfrakJ}.
\end{proof}

\subsection{Proof of Lemma \ref{lemma:2m_GL2square}}
Using the uniform bound in Lemma \ref{lemma:mathfrakJ} and \eqref{eqn:ODX_J}, we have
\begin{equation*}
        \left|\int_{-\infty}^{+\infty}W_1\Big(\frac{y}{Y}\Big)\mathscr O_X(y)\dd y\right|
        \ll K^{\varepsilon}
        \sum_{c\asymp \frac{M^2}{X}}\frac{1}{c^2}
        \sum_{n_1\asymp \frac{cT}{M}}
        \sum_{n_2\asymp \frac{cT}{M}\atop |n_1-n_2|\ll \frac{cT^{1+\varepsilon}}{MY}}
        \max_\pm|K_\pm(n_1,n_2;c)|\frac{YM^2}{T}
        +O(K^{-A}).
\end{equation*}
By \cite[Eqn (4.15)]{LS03}, writing $c=c_1c_2$ with $(c_1,2)=1$ and $c_2\mid 2^{\infty}$, we have
\[
K_{\pm}(n_1,n_2;c)=0\quad\text{unless}\quad (n_2,c_1)\mid n_1,
\]
and, in the nonzero case,
\begin{equation}
|K_{\pm}(n_1,n_2;c)|\ll_{\varepsilon}(n_2,c_1)c_1^{3/2}c_2^{5/2+\varepsilon}.
\end{equation}
For each fixed $n_2$, the number of admissible $n_1$ in the above range is
$
\ll 1+\frac{cT^{1+\varepsilon}}{MY(n_2,c_1)}.
$
Therefore, when the $n_1,n_2$-sums are nonempty,
\begin{align*}
\sum_{n_1\asymp \frac{cT}{M}}
 \sum_{n_2\asymp \frac{cT}{M}\atop |n_1-n_2|\ll \frac{cT^{1+\varepsilon}}{MY}}
 \max_\pm|K_\pm(n_1,n_2;c)|
&\ll c_1^{3/2}c_2^{5/2+\varepsilon}
\sum_{n_2\asymp \frac{cT}{M}}
\left((n_2,c_1)+\frac{cT^{1+\varepsilon}}{MY}\right)\\
&\ll c_1^{3/2}c_2^{5/2+\varepsilon}
\frac{cT}{M}\left(1+\frac{cT^{1+\varepsilon}}{MY}\right)c^{\varepsilon},
\end{align*}
where we used the standard divisor bound
$
\sum_{n_2\asymp \frac{cT}{M}}(n_2,c_1)\ll \frac{cT}{M}c^{\varepsilon}.
$
Consequently,
\begin{align*}
        \left|\int_{-\infty}^{+\infty}W_1\Big(\frac{y}{Y}\Big)\mathscr O_X(y)\dd y\right|
        &\ll K^{\varepsilon}\sum_{\substack{c_1c_2\asymp \frac{M^2}{X}\\ (c_1,2)=1,\ c_2\mid 2^{\infty}}}
        \Big(\frac{YM}{c_1c_2}+T^{1+\varepsilon}\Big)c_1^{3/2}c_2^{5/2+\varepsilon}+O(K^{-A})\\
        &\ll T^{\varepsilon}\Big(\frac{YM^4}{X^{3/2}}+\frac{TM^5}{X^{5/2}}\Big).
\end{align*}
By \eqref{eqn:ODboundbyOD_X}, summing over the dyadic ranges gives
\begin{align*}
|\mathscr O|
&\ll T^\varepsilon\sum_{K^{2-2\varepsilon}\ll X\ll M^2\atop X:\mathrm{dyadic}}
\left(\frac{YK^2M^2}{X}+\frac{TK^2M^3}{X^2}\right)\ll T^\varepsilon\left(YM^2+\frac{TM^3}{K^2}\right).
\end{align*}
Lemma \ref{lemma:2m_GL2square} follows upon combining the bounds for $\mathcal{D}$ and $\mathscr O$.
\subsection{Proof of Proposition \ref{theorem:2m_GL3}}
Using $\lambda_{{\sym^2\phi}}(m)=\sum_{m=d^2b}\lambda_{\phi}(b^2)$ and the Cauchy--Schwarz inequality, we have
\begin{equation*}
\begin{split}
    \sum_{K\leq t_\phi\leq 2K}\int_{Y}^{2Y}&
    \left|\sum_{m\geq 1}W\Big(\frac{m}{M}\Big)\lambda_{{\sym^2\phi}}(m) e^{iT(\frac{m}{M})^{\alpha}}m^{iy}\right|^2\dd y
    \\
    &=\sum_{K\leq t_\phi\leq 2K}\int_{Y}^{2Y}
    \left|\sum_{D: \text{dyadic}\ll \sqrt{M}}\sum_{D\leq d<2D}\sum_{b \geq 1}W\Big(\frac{d^2b}{M}\Big)\lambda_{\phi}(b^2) e^{iT(\frac{d^2b}{M})^{\alpha}}(d^2b)^{iy}\right|^2\dd y\\
    &\ll M^{\varepsilon}\sup_{1\leq D\ll \sqrt{M}}\sum_{K\leq t_\phi\leq 2K}\int_{Y}^{2Y}
    \left|\sum_{D\leq d<2D}\sum_{b \geq 1}W\Big(\frac{d^2b}{M}\Big)\lambda_{\phi}(b^2) e^{iT(\frac{d^2b}{M})^{\alpha}}(d^2b)^{iy}\right|^2\dd y\\
    &\ll M^{\varepsilon}\sup_{1\leq D\ll \sqrt{M}}D\sum_{D\leq d<2D}\sum_{K\leq t_\phi\leq 2K}\int_{Y}^{2Y}
    \left|\sum_{b \geq 1}W\Big(\frac{d^2b}{M}\Big)\lambda_{\phi}(b^2) e^{iT(\frac{d^2b}{M})^{\alpha}}b^{iy}\right|^2\dd y.
\end{split}
\end{equation*}
If $D\ll \sqrt{M}T^{-\varepsilon}$, then the length of the $b$-sum is $\asymp \frac{M}{D^2}\gg T^\varepsilon.$
Using Lemma \ref{lemma:2m_GL2square}, this part is bounded by
\begin{equation*}
    \ll M^{\varepsilon}\sup_{1\leq D\ll \sqrt{M}T^{-\varepsilon}}D\sum_{D\leq d<2D}\left( K^2Y\frac{M}{d^2}+
    Y\frac{M^2}{d^4}+\frac{T(\frac{M}{d^2})^3}{K^2}\right)
    \ll  T^{\varepsilon}\Big(K^2Y M+YM^2+ \frac{TM^3}{K^2}\Big).
\end{equation*}
If $\sqrt{M}T^{-\varepsilon}\ll D\ll \sqrt{M}$, the length of the $b$-sum is $\ll T^\varepsilon$. Thus the $b$-sum is bounded by $O(T^\varepsilon)$ trivially. This part contributes
\begin{equation*}
    \ll M^{\varepsilon}\sup_{\sqrt{M}T^{-\varepsilon}\ll D\ll \sqrt{M}}D^2K^2YT^\varepsilon
    \ll  T^{\varepsilon}K^2Y M.
\end{equation*}
This finishes the proof of Proposition \ref{theorem:2m_GL3}.

\section{Lower bound for the first moment of $L$-functions}\label{sec:lowerboundforZ}

Fix a nonnegative function $V\in C_c^\infty(1,2)$ with $\int_1^2V(x)\dd x>0$.
We have
\begin{align}\label{eqn:lowerbound1st}
  \int_{T}^{2T}\Big|Z(t,{\sym^2\phi})V\Big(\frac{t}{T}\Big)\Big|\dd t\geq
  \Big|\int_T^{2T} L\Big(\frac{1}{2}+it,{\sym^2\phi}\Big)V\Big(\frac{t}{T}\Big) \dd t\Big|.
\end{align}
Let $K\leq t_\phi\leq 2K$ and
$T_0=\max{(T^{3+\varepsilon},T^{1+\varepsilon}K^2)}$.
Consider the integral
\begin{align*}
  \frac{1}{2\pi i}\int_{(3)}L\Big(\frac{1}{2}+it+u,{\sym^2\phi}\Big)\frac{e^{u^2}T_0^{u}}{u}
  \dd u.
\end{align*}
By shifting the line of integration and using the functional equation, we obtain
\begin{align*}
  L\Big(\frac{1}{2}+it,{\sym^2\phi}\Big)=\sum_{n\geq 1}
  \frac{\lambda_{\sym^2\phi}(n)}{n^{\frac{1}{2}+it}}V_1(n)
  +\sum_{n\geq 1}\frac{\lambda_{\sym^2\phi}(n)}{n^{\frac{1}{2}-it}}V_2(n,{\sym^2\phi}),
\end{align*}
where
\begin{align*}
  V_1(y)=\frac{1}{2\pi i}\int_{(3)}\frac{e^{u^2}}{u}\frac{y}{T_0}^{-u}\dd u,
\end{align*}
and
\begin{align*}
  V_2(y,{\sym^2\phi})=\frac{1}{2\pi i}\int_{(3)}\frac{e^{u^2}}{u}
  \frac{L_\infty(\frac{1}{2}-it+u,{\sym^2\phi})}{L_\infty(\frac{1}{2}+it-u,{\sym^2\phi})}
  (yT_0)^{-u}\dd u.
\end{align*}
Again, by shifting the contour and applying Stirling's formula, we deduce
\begin{align}\label{eqn:appL}
  L\Big(\frac{1}{2}+it,{\sym^2\phi}\Big)=\sum_{n\leq T^{3+\varepsilon}}
  \frac{\lambda_{\sym^2\phi}(n)}{n^{\frac{1}{2}+it}}V_1(n)
  +O(T^{-A}).
\end{align}
Substituting \eqref{eqn:appL} into \eqref{eqn:lowerbound1st}, the
resulting $t$-integral becomes
\begin{align*}
  \int_T^{2T}n^{-it}V\Big(\frac{t}{T}\Big) \dd t,
\end{align*}
which is $\ll T^{-A}$ for $n>1$ by repeated integration by parts. Since $\lambda_{\sym^2\phi}(1)=1$ and $V_1(1)=1+O(T^{-A})$, the term $n=1$ equals $T\int_1^2V(x)\dd x+O(T^{-A})$. Hence, we finally obtain
\begin{equation}\label{eqn:Zlowerbound}
  \int_{T}^{2T}\Big|Z(t,{\sym^2\phi})V\Big(\frac{t}{T}\Big)\Big|\dd t
  \gg_V T.
\end{equation}

\section{Proof of Theorem \ref{theorem:ZmomentTlarge} and Theorem \ref{theorem:zero}}
By Lemma \ref{lemma:I_boundseparate}, applied with $\varepsilon/10$ in place of $\varepsilon$, and the spectral Weyl law, we have for $K^{1+\varepsilon}\leq T\leq K^{2-\varepsilon}$,
\begin{multline*}
\sum_{K\leq t_\phi\leq 2K}\left|\int_{\mathbb{R}}V\Big(\frac{t}{T}\Big)Z(t,\sym^2\phi)\dd t\right|^2
\\\ll T^{-1/2}
\sum_{K\leq t_\phi\leq 2K}\int_{u\asymp K^2/T}
\left|\sum_{n\geq1}V_3\Big(\frac{n}{T^{3/2}}\Big)\lambda_{\sym^2\phi}(n)
e^{-3\pi i n^{2/3}}n^{-iu}\right|^2\dd u
+O_{V,\varepsilon}\big(K^2T^{3/2+\varepsilon/10}\big).
\end{multline*}
Here $V_3$ is the fixed real-valued weight in Lemma \ref{lemma:I_boundseparate}.
Since $V_3$ and $\lambda_{\sym^2\phi}(n)$ are real, taking complex conjugates does not change the absolute value of the inner sum and replaces
$e^{-3\pi i n^{2/3}}n^{-iu}$ by $e^{3\pi i n^{2/3}}n^{iu}$.

We cover the range $u\asymp K^2/T$ by $O(1)$ intervals $[Y,2Y]$ with $Y\asymp K^2/T$.
On each interval, we apply Proposition \ref{theorem:2m_GL3} with
$
\alpha=\frac23, M=T^{3/2}, W=V_3.
$
Note $1\leq Y\leq T^{1-\varepsilon/10}$ and $ T\geq K^{1+\varepsilon/10}$.
Summing over these intervals, we obtain
\begin{multline*}
\sum_{K\leq t_\phi\leq2K}\int_{u\asymp K^2/T}
\left|\sum_{n\geq1}V_3\Big(\frac{n}{T^{3/2}}\Big)\lambda_{\sym^2\phi}(n)
e^{3\pi i n^{2/3}}n^{iu}\right|^2\dd u\\
\ll_{V,\varepsilon}T^{\varepsilon/10}
\left(\frac{K^2}{T}K^2T^{3/2}+\frac{K^2}{T}T^3+\frac{T(T^{3/2})^3}{K^2}\right)
=T^{\varepsilon/10}
\left(K^4T^{1/2}+K^2T^2+\frac{T^{11/2}}{K^2}\right).
\end{multline*}
Multiplying by $T^{-1/2}$ and including the preceding error term gives
\begin{equation*}
\sum_{K\leq t_\phi\leq2K}\left|\int_{\mathbb R}V\Big(\frac{t}{T}\Big)Z(t,\sym^2\phi)\dd t\right|^2
\ll_{V,\varepsilon}T^{\varepsilon/10}
\left(K^4+T^{3/2}K^2+\frac{T^5}{K^2}\right).
\end{equation*}
This completes the proof of Theorem \ref{theorem:ZmomentTlarge}.\par
To prove Theorem \ref{theorem:zero}, fix a nonnegative function $V\in C_c^\infty(1,2)$ with $\int_1^2V(x)\dd x>0$.
Suppose that $K^{1+\varepsilon}\leq T\leq K^{4/3-\varepsilon}$.
Using Theorem \ref{theorem:ZmomentTlarge} with the smaller loss $T^{\varepsilon/10}$, we have
\begin{equation}\label{eqn:UpperBoundIneqChain}
 \sum_{K\leq t_\phi\leq 2K}\left|\int_{\mathbb{R}}V\Big(\frac{t}{T}\Big)Z(t, {\sym^2\phi})\dd t\right|^2
 \ll_{V, \varepsilon}  T^{\varepsilon/10} K^2T^2\left(\frac{K^2}{T^2}+T^{-1/2}+\frac{T^3}{K^4}\right)
    \ll K^2T^{2-\varepsilon}.
\end{equation}
For every $\phi$ with $K\leq t_\phi\leq 2K$ and $N_0(T,\sym^2\phi)=0$, the continuous real-valued function $Z(t,\sym^2\phi)$ has constant sign on $[T,2T]$. Since $V$ is nonnegative, \eqref{eqn:Zlowerbound} gives
\[
\left|\int_{\mathbb{R}}V\Big(\frac{t}{T}\Big)Z(t,\sym^2\phi)\dd t\right|
=\int_T^{2T}V\Big(\frac{t}{T}\Big)|Z(t,\sym^2\phi)|\dd t\gg_V T.
\]
It follows from \eqref{eqn:UpperBoundIneqChain} that
\[
T^2\sum_{K\leq t_\phi\leq 2K\atop N_0(T,\sym^2\phi)=0}1
\ll_{V,\varepsilon}T^{\varepsilon/10}
\left(K^4+T^{3/2}K^2+\frac{T^5}{K^2}\right).
\]
Since $T\leq K^{4/3-\varepsilon}$, we have
$K^2T^{-1/2}\leq K^4T^{-2}$. Hence
\[
\sum_{K\leq t_\phi\leq 2K\atop N_0(T,\sym^2\phi)=0}1
\ll_{\varepsilon}T^{\varepsilon/10}
\left(\frac{K^4}{T^2}+\frac{T^3}{K^2}\right)
\ll_{\varepsilon}K^2T^{-\varepsilon}.
\]
Here $V$ is fixed once and for all. By the spectral Weyl law,
$\sum_{K\leq t_\phi\leq 2K}1\asymp K^2$, and therefore
\begin{align*}
\sum_{K\leq t_\phi\leq 2K\atop N_0(T,\sym^2\phi)\geq 1}1
&=\left(1+O_{\varepsilon}\left(T^{\varepsilon/10}
\left(\frac{K^2}{T^2}+\frac{T^3}{K^4}\right)\right)\right)
\sum_{K\leq t_\phi\leq 2K}1.
\end{align*}
This proves Theorem \ref{theorem:zero}.



\end{document}